\documentclass[11pt,reqno]{amsart}
\usepackage[T1]{fontenc}
\usepackage{lmodern,amsmath,amssymb,mathtools,microtype}
\usepackage[letterpaper,textwidth=6.16in,textheight=9in,centering]{geometry}
\usepackage{xcolor}
\usepackage[colorlinks=true,linkcolor=blue!45!black,citecolor=blue!45!black,
  urlcolor=blue!45!black,bookmarksnumbered=true,pdflang={en}]{hyperref}
\hypersetup{pdftitle={Flat Hessian metrics of Minkowski norms at finite regularity},
  pdfauthor={Ming Li and Kefeng Liu}}
\newtheorem{maintheorem}{Theorem}

\newtheorem{lemma}{Lemma}[section]
\newtheorem{proposition}[lemma]{Proposition}
\newtheorem{corollary}[lemma]{Corollary}
\theoremstyle{remark}
\newtheorem*{remark}{Remark}
\numberwithin{equation}{section}
\newcommand{\R}{\mathbb R}
\newcommand{\C}{\mathbb C}
\newcommand{\rank}{\operatorname{rank}}
\newcommand{\Span}{\operatorname{span}}

\newcommand{\loc}{\mathrm{loc}}
\newcommand{\ang}{\mathsf C}
\newcommand{\arx}[1]{\href{https://arxiv.org/abs/#1}{arXiv:#1}}
\newcommand{\diam}{\operatorname{diam}}
\newcommand{\HH}{\mathcal H}
\newcommand{\diver}{\operatorname{div}}
\title[Flat Hessian metrics at finite regularity]
      {Flat Hessian metrics of Minkowski norms\\ at finite regularity}
\author{Ming Li}
\author{Kefeng Liu}
\address{Mathematical Science Research Center, Chongqing University of Technology}
\email[Ming Li]{mingli@cqut.edu.cn}
\email[Kefeng Liu]{kefengliu@cqut.edu.cn}

\date{}

\begin{document}
\begin{abstract}
Let \(g=D^2E\) be the positive definite, flat Hessian metric of a
Minkowski energy in dimension \(n\ge3\). We prove that \(E\) is
quadratic if \(E\in C^3\cap W^{4,2}_{\loc}\) for \(n=3\), or if
\(E\in C^4\cap W^{5,p}_{\loc}\) for \(n\ge4\) and some \(p>3/2\).
The higher-dimensional proof uses fifth weak derivatives only near the
corank-three part of the boundary of the angular cubic's high-rank set.
If this part has \(\sigma\)-finite \((n-2)\)-dimensional Hausdorff
measure, \(C^4\) suffices.
\end{abstract}
\maketitle

\section{Introduction}\label{sec:intro}
Let \(V\) be a real vector space of dimension \(n\ge3\), and put
\(V^\circ=V\setminus\{0\}\). Consider an energy
\(E:V^\circ\to(0,\infty)\) with
\[
        E(ty)=t^2E(y)\quad(t>0),\qquad g=D^2E>0 ,
\]
where \(D\) is the usual affine derivative. We call \(E\) quadratic if
\(2E(y)=q(y,y)\) for a positive definite symmetric bilinear form \(q\)
on \(V\). This says precisely that the Minkowski norm \(F=\sqrt{2E}\)
comes from an inner product. The Laugwitz problem asks whether flatness
of \(g\) implies this conclusion. We proved this for real-analytic norms in dimension at least
three \cite[Theorem~4.11]{LLanalytic}. Now we consider the
number of derivatives of the energy needed for this conclusion.

\begin{maintheorem}\label{thm:main}
A positive two-homogeneous \(E\) with flat \(D^2E>0\) is quadratic
under either of the following hypotheses.
\[
\begin{array}{ll}
n=3:     & E\in C^3\cap W^{4,2}_{\loc},\\
n\ge4:   & E\in C^4\cap W^{5,p}_{\loc}\quad\text{for some }p>3/2 .
\end{array}
\]
\end{maintheorem}

All regularity is on \(V^\circ\). In dimension three flatness means
\(d\Gamma+\Gamma\wedge\Gamma=0\) in distributions, where
\(\Gamma=\tfrac12g^{-1}dg\). In higher dimensions the curvature is
classical. The first line includes \(C^{3,1}_{\loc}\). The second
includes \(C^{4,1}_{\loc}\), and permits \(p=2\). Positive homogeneity
allows \(E(-y)\ne E(y)\).

On the indicatrix \(\Sigma=\{2E=1\}\), let
\(\ang=\tfrac12D^3E|_{(T\Sigma)^3}\) and
\(\rho=\rank(X\mapsto\ang(X,\cdot,\cdot))\). Put \(m=n-1\) and
\begin{equation}\label{eq:interface}
 U=\{\rho\ge m-1\},\qquad S_3=\partial_\Sigma U\cap\{\rho=m-3\}.
\end{equation}
\begin{maintheorem}\label{thm:thin}
Let \(n\ge4\), \(E\in C^4\), and \(g\) be flat. If \(S_3\) has
\(\sigma\)-finite \(\mathcal H^{m-1}\) measure, then \(E\) is quadratic.
\end{maintheorem}
Here \(\HH^{m-1}\) is Hausdorff measure for the induced metric.
The hypothesis holds if \(S_3\) is contained in countably many
\(C^1\) hypersurfaces of \(\Sigma\). In Theorem~\ref{thm:main} the
additional \(W^{5,p}_{\loc}\) assumption is needed only on an open
conical neighbourhood of the rays through \(S_3\). Earlier \(C^4\)
criteria using linear symmetries or a quadratic hyperplane section
appear in \cite[Lemma~6.2 and Proposition~11.3]{LL}. Theorem \ref{thm:main} extends the flat Hessian rigidity results in \cite{MZ,LMZ} to finite regularity. 

The dimension bound is sharp. On a two-dimensional vector space,
arclength \(s\) on the indicatrix gives the Hessian metric the local
form \(dr^2+r^2ds^2\), where \(r=F\). This is flat for every strongly
convex norm. For example, \(F(y)=|y|+b y_1\), \(0<b<1\), is smooth
on \(V^\circ\) and nonreversible. Its Hessian metric is
\(dF\otimes dF+F D^2|y|\). The second term is positive transverse
to the radial line, and the first is positive on that line since
\(dF_y(y)=F(y)>0\).

For \(n=3\), Sections~\ref{sec:cone} and~\ref{sec:surface} suffice.
For \(n\ge4\), the rank gap \(\rho\ne m-2\) leaves two critical
images to estimate. Both reduce to maps \(\mathbb R^k\to\mathbb R^{k-2}\).
Only \(k=3\) requires a hypothesis beyond \(C^4\).

\section{Euclidean coordinates and the angular cubic}\label{sec:cone}
Euler's identities and the Hessian connection formula give
\begin{align}
 g_y(y,y)&=2E(y),&
 (D^3E)_y(y,\cdot,\cdot)&=0, \label{eq:euler}\\
 2\Gamma&=g^{-1}dg,&
 R^g=d\Gamma+\Gamma\wedge\Gamma&=-\Gamma\wedge\Gamma .
 \label{eq:mc}
\end{align}
Indeed \(d(g^{-1}dg)=-(g^{-1}dg)\wedge(g^{-1}dg)\). At the
three-dimensional regularity, \(g\in C^1\cap W^{2,2}_{\loc}\) and
\(\Gamma\in C^0\cap W^{1,2}_{\loc}\), so this calculation holds
weakly. In both cases flatness gives
\[
              d\Gamma=0,\qquad [\Gamma_i,\Gamma_j]=0 .
\]

We need a parallel orthonormal coframe \(P\) with \(dP=P\Gamma\).
For a \(C^2\) metric this is the usual flat coframe. For the weak
case, mollify \(\Gamma\) on an interior ball about \(x_0\). On smaller balls,
\[
 \Gamma_\epsilon\longrightarrow\Gamma\ \text{uniformly},\qquad
 R_\epsilon=\Gamma_\epsilon\wedge\Gamma_\epsilon\longrightarrow0
 \ \text{uniformly}.
\]
Pull \(\Gamma_\epsilon\) back by \((t,x)\mapsto x_0+t(x-x_0)\)
and denote its components by \(G_t,G_i\). Parallel transport along
the radius solves \(H'=HG_t,\ H(0)=P_0\). Differentiation gives
\[
 U_i=\partial_{x_i}H-HG_i,\qquad
 U_i'=U_iG_t+H(R_\epsilon)_{it},\qquad U_i(0)=0 ,
\]
where the last curvature is pulled back by the same map. Hence
\(\|U_i(1)\|_\infty\le C\|R_\epsilon\|_\infty\).
The radial solutions \(P_\epsilon=H(1,\cdot)\) converge uniformly,
and \(\partial_iP_\epsilon-P_\epsilon\Gamma_{\epsilon,i}\to0\)
uniformly. Their limit is \(C^1\) and solves \(dP=P\Gamma\).
Metric compatibility gives \(P^tP=g\) for an orthonormal initial
coframe. Local solutions differ by constant orthogonal matrices.
Simple connectivity of \(V^\circ\) gives a global coframe.

By \eqref{eq:euler}, \(\Gamma_i(y)y=0\) and
\(\sum_j y^j\Gamma_j(y)=0\). Hence
\[
 z(y)=P(y)y,\qquad Dz=P,\qquad |z(y)|^2=2E(y),\qquad P(ty)=P(y).
\]
Radial projection identifies \(\Sigma\) with an auxiliary unit sphere.
The local diffeomorphism \(z|_\Sigma:\Sigma\to S^m\) is a covering
by compactness and a diffeomorphism by simple connectivity. Extend
radially. The resulting coordinates are \(C^2\) in dimension three
and \(C^3\) under \(E\in C^4\).

Put \(A=\nabla^g-D\). Lowering the output index gives
\(\langle A_XY,Z\rangle=\tfrac12D^3E(X,Y,Z)\), with the left side
written in developed coordinates. There \(D=\nabla^0-A\), where
\(\nabla^0\) is the Cartesian connection. Equations \eqref{eq:euler}
and \eqref{eq:mc} now give
\begin{equation}\label{eq:flat}
        [A_X,A_Y]=0,\qquad dA=0,\qquad A_Xz=0 .
\end{equation}
Indeed \(0=R^D=-dA+A\wedge A\). In the weak case \(dP=P\Gamma\)
also gives \(P\in W^{2,2}_{\loc}\), so the same change-of-frame
identity follows by weak differentiation of the inverse Jacobian.

The Cartesian cubic is homogeneous of degree \(-1\). Its restriction
\(\ang\) to \(S^m\) satisfies
\[
          (\nabla_X\ang)(Y,Z,W)=(\nabla_Y\ang)(X,Z,W).
\]
This is the Codazzi equation. The normal terms vanish by
\eqref{eq:flat}. We call a symmetric cubic \emph{commuting} if the
self-adjoint endomorphisms obtained by insertion of tangent vectors
commute in pairs. Under the
first hypothesis of Theorem~\ref{thm:main}, \(\ang\in C^0\cap W^{1,2}\)
and this equation is weak. Under \(E\in C^4\), \(\ang\in C^1\).
Where \(E\in W^{5,p}_{\loc}\) as well, \(\ang\in W^{2,p}_{\loc}\).
For the Sobolev assertions first work on an annulus in the \(z\)
coordinates. Composition by the coordinate maps and multiplication
by the coframe preserve the indicated orders. Fubini on radial
slices and homogeneity then give the assertions on \(S^m\), including
the tangential weak equation.

The commuting self-adjoint insertions diagonalize simultaneously.
Total symmetry gives
\begin{equation}\label{eq:angular-axes}
       \ang=\sum_{j=1}^m\lambda_j(e_j^\flat)^3,\qquad
       \alpha_j=\lambda_j e_j^\flat .
\end{equation}
An insertion by a generic \(X\) has simple eigenvalues
\(\lambda_j\langle X,e_j\rangle\) on the nonzero axes. Spectral
projection gives each such line the local regularity of \(\ang\).
The number of these axes is \(\rho\). Their forms \(\alpha_j\) are
independent of the signs of the unit vectors. For a unit axis \(e\)
with coefficient \(\lambda\), Codazzi gives, when \(X,Y\perp e\),
\[
 X\lambda=\lambda\langle\nabla_e e,X\rangle,\qquad
 \lambda\langle\nabla_Xe,Y\rangle
       =\lambda\langle\nabla_Ye,X\rangle .
\]
These identities say \(d(\lambda e^\flat)=0\). They apply to a
zero coefficient in an adapted frame and hold almost everywhere for
a continuous \(W^{1,2}\) adapted frame. They hold on the cone with
\(\nabla^0\) in place of \(\nabla\).

\section{Fibres of the frame map}\label{sec:fibres}

In this section \(m\ge3\), \(A\in C^1\) and \(A\not\equiv0\).
 Fix \(z_0\in S^m\). For \(\sigma\in\R\) define \(H_\sigma\) and \(Y_\sigma\) on the punctured cone by
\begin{equation}\label{eq:unitary}
 dH_\sigma=-i\sigma A H_\sigma,\qquad H_\sigma(z_0)=I,\qquad
 Y_\sigma(z)=H_\sigma(z)^{-1}z .
\end{equation}
The connection \(d+i\sigma A\) is flat by \eqref{eq:flat} and unitary since each \(A_X\) is real symmetric. The solution \(H_\sigma\) is global and constant on rays. Differentiating \(Y_\sigma\) and using \(A_Xz=0\) gives \(dY_\sigma(X)=H_\sigma^{-1}X\). Thus \(Y_\sigma|_{S^m}\) is an isometric immersion into the real unit sphere of \(\C^n\). Set \(\Psi=H_1|_{S^m}\). The equation for \(H_1\) gives \(\Psi\in C^2\). Where \(A\in W^{2,p}_{\loc}\)
it also gives \(\Psi\in W^{3,p}_{\loc}\), by differentiating twice in angular coordinates. Equations \eqref{eq:angular-axes} and \eqref{eq:unitary} give
\[
 \ker d\Psi_z=\{X\in T_z S^m:A_X=0\},\qquad
 \rank d\Psi_z=\rank\ang_z .
\]

The spherical image of \(Y_1\) contains no antipodal pair. Indeed, the distance between image points is at most the distance between their preimages. Antipodal image points would therefore have antipodal preimages \(z,-z\). Every great semicircle from \(z\) to \(-z\) would map to a unit-speed great semicircle. Its initial position \(H_1(z)^{-1}z\) and velocity \(H_1(z)^{-1}v\) determine the image for every unit \(v\perp z\). Thus \(Y_1\) would agree with the same real-linear isometry on the whole sphere and, by homogeneity, on the cone. The identity \(dY_1=H_1^{-1}\) on the real coordinate basis would then make \(H_1\) constant, contrary to \eqref{eq:unitary} and \(A\not\equiv0\).

If \(\Psi(z)=\Psi(w)\), the same unitary matrix takes \(Y_1(z),Y_1(w)\) to \(z,w\), so the distance inequality is an equality. Along the short great arc \(\gamma\) between \(z\) and \(w\), parametrized by arclength with \(v=\dot\gamma\), we have
\[
 (Y_1\circ\gamma)''=-Y_1(\gamma)+iH_1^{-1}A_vv.
\]
The image arc minimizes length, hence \(A_vv=0\). Formula \eqref{eq:angular-axes} gives \(A_v=0\), so \(\Psi\) is constant along \(\gamma\). Every fibre is therefore compact and geodesically convex. It lies in an open hemisphere. Otherwise its Euclidean convex hull would contain zero. In a minimal positive dependence between its points, the directions of the successive nonzero partial sums belong to the fibre by short-arc convexity. The last summand is opposite the preceding sum, contradicting the exclusion of antipodes. In particular, each fibre is contractible.

\begin{lemma}\label{lem:fibre}
The nonzero axes and their number are constant on a fibre of \(\Psi\).
Along each great arc \(\gamma\) in the fibre, a fixed unit axis has
coefficient \(\lambda\ne0\) with \(1/\lambda=\ell\circ\gamma\) for some
\(\ell\in(\R^n)^*\).
\end{lemma}

\begin{proof}
Use a local unit axis \(e\) of the cubic on the cone and write \(\lambda=\langle A_e e,e\rangle\ne0\). For \(X,Y\perp e\), exchanging the derivative and the first cubic slot in the Codazzi equation gives
\begin{equation}\label{eq:fibre-shape}
 \lambda\langle\nabla_X^0e,Y\rangle
       =-\langle A_X\nabla_e^0e,Y\rangle .
\end{equation}
On a great arc of the fibre we have \(A_{\dot\gamma}=0\), so \(\dot\gamma\perp e\) and \(\nabla^0_{\dot\gamma}e=0\).

Flow a short subarc by \(W=e/\lambda\), and denote the resulting variation by \(z(s,t)\), where \(z(s,0)=\gamma(s)\). Set \(J=\partial_s z\). A local primitive \(x\) of \(\lambda e^\flat\) is constant on the original arc, and \(dx(W)=1\). Thus \(x(z(s,t))=x(\gamma(0))+t\), so \(J\perp e\). Put \(H=H_1(z(s,t))\), \(U=\partial_sH\) and let \(\Pi_e=e\otimes e^\flat\) denote the orthogonal projection. By \eqref{eq:unitary},
\[
 \partial_tH=-i\Pi_eH,\qquad U=-iA_JH,\qquad
 \partial_tU=-i(\partial_s\Pi_e)H-i\Pi_e U.
\]
The last identity follows by differentiating the integral equation for \(H\) in \(s\). On a compact subbox with \(\lambda\ne0\), \eqref{eq:fibre-shape} gives \(|\nabla^0_J e|\le C|A_J|\). Unitarity of \(H\) therefore yields \(|\partial_t U|\le C'|U|\). Since \(U(s,0)=0\), Gronwall's inequality gives \(U=0\), then \(A_J=0\) and \(\nabla^0_Je=0\). Consequently \(e=e(t)\) along the variation. Differentiating \(\langle e(t),z(s,t)\rangle=0\) at \(t=0\) gives
\[
 \lambda(\gamma(s))^{-1}=-\langle e'(0),\gamma(s)\rangle .
\]
Only first derivatives of the cubic enter this variation.

Along the unit-speed great arc each local expression for \(u=1/\lambda\) solves \(u''+u=0\). Uniqueness for this equation identifies the expressions on the whole interval of continuation. Thus \(u\) stays bounded at each endpoint, and \(\lambda\) stays bounded there by continuity of \(A\). Since the axis is fixed, its limiting coefficient is \(\langle A_e e,e\rangle\ne0\), so the axis continues by its simple spectral projection. An arc joining two points of the fibre carries every nonzero axis at either endpoint to the other. This proves both assertions.
\end{proof}

\section{The surface equation and the rank gap}\label{sec:surface}

\begin{lemma}\label{lem:surface}
On a closed oriented smooth surface of curvature \(\kappa\ge0\), a commuting
Codazzi cubic \(T\in C^0\cap W^{1,2}\) vanishes wherever \(\kappa>0\).
\end{lemma}
\begin{proof}
Codazzi is understood weakly. On \(\Omega=\{|T|>0\}\) take local oriented eigenframes. One contraction has two distinct eigenvalues locally. Its spectral projections depend smoothly on its entries, giving continuous \(W^{1,2}_{\loc}\) frames. For \(\theta^1,\theta^2\) the dual frame, put
\[
 T=a(\theta^1)^3+b(\theta^2)^3,\quad
 \eta=a\theta^1-b\theta^2,\quad Z=be_1+ae_2,\quad
 \omega=\langle\nabla e_1,e_2\rangle .
\]
The product rule and the Codazzi identities give, almost everywhere,
\[
 d(a\theta^1)=d(b\theta^2)=0,\qquad
 a\omega(e_2)+b\omega(e_1)=0.
\]
Indeed the second identity follows by comparing
\((\nabla_{e_2}T)(e_1,e_1,e_2)\) and \((\nabla_{e_1}T)(e_2,e_1,e_2)\). Thus \(\omega=\beta\eta\) for \(\beta\in L^2_{\loc}(\Omega)\). Indeed \(|\eta|=|T|\) is bounded below on compact subsets of \(\Omega\). In a local smooth frame the continuous adapted frame is a rotation through a \(W^{1,2}_{\loc}\) angle. Its connection form differs from the smooth connection form by the differential of that angle. Hence \(d\omega=-\kappa\,dS\) in distributions. As \(\iota_ZdS=-\eta\),
\begin{equation}\label{eq:transport}
             \diver_h Z=0,\qquad \diver_h(\beta Z)=\kappa .
\end{equation}

We justify the chain rule needed in \eqref{eq:transport}. In coordinates of area density \(\mu\), write \(X=\mu Z\), \(v=\beta\), and \(s=\mu\kappa\). Then \(\diver X=0\), \(\diver(vX)=s\), \(X\in W^{1,2}_{\loc}\), \(v\in L^2_{\loc}\). For a mollifier \(\rho_\delta\),
\[
 r_\delta=X\cdot\nabla(v*\rho_\delta)-(\diver(vX))*\rho_\delta
   =\int\nabla\rho_\delta(y)\cdot[X(x)-X(x-y)]v(x-y)\,dy.
\]
On a smaller chart \(\|r_\delta\|_1\le C\|DX\|_2\|v\|_2\), using the translation estimate for \(W^{1,2}\) on a slightly larger chart. For smooth \(v\), \(r_\delta\to0\) in \(L^1\) since \(\diver X=0\). Approximation in \(L^2\) gives the same convergence for \(v\). Multiply \(X\cdot\nabla(v*\rho_\delta)=s*\rho_\delta+r_\delta\) by \(b_0'(v*\rho_\delta)\), where \(b_0(t)=\arctan t\). Boundedness of \(b_0'\), almost-everywhere convergence on a subsequence, and \(L^1\) convergence of \(s*\rho_\delta\) give
\[
       \diver_h V=\frac{\kappa}{1+\beta^2},
       \qquad V=(\arctan\beta) Z,\qquad |V|\le \tfrac{\pi}{2}|T| .
\]
This is the local commutator argument for transport equations \cite{DL}. Under a quarter-turn of the adapted frame, \(Z\) and \(\beta\) both change sign. The vector \(V\) and its divergence therefore descend to \(\Omega\).

Using a smooth cutoff profile, put \(\chi_\varepsilon=\chi(|T|/\varepsilon)\), chosen to be zero for \(|T|\le\varepsilon\) and one for \(|T|\ge2\varepsilon\). Its support is compact in \(\Omega\). It is a valid Sobolev test function by local smoothing, since \(V\) and its divergence are locally bounded. Integration gives
\[
 \left|\int_\Omega\chi_\varepsilon\frac{\kappa}{1+\beta^2}\,dS\right|
 \le C\int_{\{\varepsilon<|T|<2\varepsilon\}}|\nabla T|\,dS
 \longrightarrow0 .
\]
The right side tends to zero by absolute continuity of the integral. The integrand in the limit on the left is strictly positive almost everywhere in the open set \(\Omega\cap\{\kappa>0\}\). That set must be empty.
\end{proof}

For \(n=3\), apply Lemma~\ref{lem:surface} to the round \(S^2\).
Then \(\ang=0\). Equations \eqref{eq:euler} and \eqref{eq:flat} give
\[
                    D^3E=0,\qquad 2E(y)=D^2E(y)(y,y).
\]
This proves the first assertion of Theorem~\ref{thm:main}.

For the local rank argument we also need the orbit form of \eqref{eq:transport}. For a \(C^1\) cubic work on the finite cover of its
nonzero set by ordered, positively oriented eigenframes. There \(Z\) is \(C^1\)
and nonvanishing, and \(\beta\) is continuous. In a flow box for \(Z\),
\(\diver Z=0\) makes the area density independent of time.
Integration of \(\diver(\beta Z)=\kappa\), first on almost every
orbit and then by continuity on every orbit, gives
\begin{equation}\label{eq:surface-time}
       \beta(\phi_t x)-\beta(x)=\int_0^t\kappa(\phi_s x)\,ds,
       \qquad |Z|=|T|.
\end{equation}

\begin{proposition}\label{prop:rank-gap}
For \(m=n-1\ge3\), the angular cubic has no point of rank \(m-2\).
\end{proposition}

\begin{proof}
Suppose that a fibre \(K\) of \(\Psi\) has rank \(r=m-2\).
By Lemma~\ref{lem:fibre} its nonzero axes are fixed ambient lines.
On \(K\) the \(r\) coefficients have magnitudes bounded above and
bounded away from zero. Choose an ambient vector whose components on
these axes have successively separated magnitudes. Inserting its
tangential projection gives \(r\) simple nonzero eigenvalues throughout
\(K\). The corresponding axes extend as \(C^1\) line fields on a
common neighbourhood.

In coordinates on a hemisphere given by central projection, \(K\) is
convex. On a small convex neighbourhood take primitives of the \(r\)
closed eigenforms. Each primitive is constant on \(K\), since its
differential annihilates the tangents to the great-circle arcs in
\(K\). The common level through \(K\) is a \(C^2\) surface \(L\)
near \(K\). Indeed the \(r\) fixed axes are normal to the great
two-sphere containing \(K\), and the matrix of normal derivatives on
\(K\) is diagonal with nonzero entries. By the implicit function
theorem the level is locally a graph over this two-sphere. Uniqueness
of the normal coordinates on overlaps and compactness give one graph
over a neighbourhood of \(K\).

The tangent bundle of \(L\) is the orthogonal complement of the
continued axes. The restriction \(T=\ang|_{(TL)^3}\) satisfies the
intrinsic Codazzi and commutation equations. In the Codazzi equation
each normal correction has one normal and two tangential slots, hence
vanishes. For a continued unit axis \(e_i\), the mixed Codazzi equation
on \(S^m\) gives
\[
 \lambda_i\langle\nabla_X e_i,Y\rangle
 =-T(X,Y,\operatorname{pr}_{TL}\nabla_{e_i}e_i),\qquad X,Y\in TL.
\]
Thus the second fundamental form of \(L\) vanishes on \(\{T=0\}\),
and the Gauss equation gives \(\kappa=1\) there. The induced metric
is \(C^1\). The Gauss equation represents its curvature by a
continuous function, and \(d\omega=-\kappa\,dS\) holds weakly. To see
this, approximate the local graph in \(C^2\) by smooth graphs. Their
second fundamental forms and, in frames obtained by orthonormalizing
coordinate tangent vectors, their connection forms converge uniformly.
The two structure equations pass to the limit. A \(C^1\) rotation to
the eigenframe preserves the weak curvature equation.

Take a compact surface neighbourhood of \(K\) on which \(\kappa\ge c>0\),
with \(K\) in its interior. Let \(Z_0\) be its compact zero set of \(T\).
At each point of \(Z_0\), \(d(\Psi|_L)=0\). Each real matrix entry
of \(\Psi|_L\) is \(C^2\), so its critical values on the surface have
measure zero by Sard's theorem. Its image on each component of \(Z_0\)
is consequently a single value. The component containing \(K\) lies
in a single fibre and hence equals \(K\). In a compact Hausdorff space
a component is the intersection of its clopen neighbourhoods. Thus
there is a relatively clopen subset of \(Z_0\) containing \(K\) and
disjoint from the boundary of the surface neighbourhood. Choose a
cutoff supported in the interior, equal to one near this subset and
zero near the rest of \(Z_0\). For a regular intermediate value, take
the component \(D\) of the superlevel set containing \(K\). Then
\(D\) is relatively compact and \(\partial D\cap Z_0=\varnothing\).

Put \(\Omega=D\cap\{|T|>0\}\). Choose \(B>\sup_{\partial D}|\beta|\),
where the supremum is taken on the lifted boundary. Since \(T\ne0\)
there, compactness and continuity give \(|\beta|<B\) on a boundary
collar. Set
\[
 q(s)=e^{-s^2}\bigl(\max\{|s|-B,0\}\bigr)^2,\qquad
 b(s)=\int_0^s q(a)\,da .
\]
The function \(b\) is odd and bounded, and \(q=b'\) is even and
positive for \(|s|>B\). Both vanish on \([-B,B]\). Equation
\eqref{eq:surface-time} gives the derivative of \(b(\beta)\) along
each orbit. The area density in a flow box is independent of time,
so in distributions
\[
 V=b(\beta)Z,\qquad \diver V=\kappa q(\beta),\qquad
 |V|\le\|b\|_\infty |T|.
\]
A quarter-turn of the frame changes the signs of both \(\beta\) and
\(Z\). Hence \(V\) and its divergence descend to \(\Omega\) and vanish
on the boundary collar.

Use the cutoff \(\chi_\varepsilon=\chi(|T|/\varepsilon)\) of
Lemma~\ref{lem:surface}, multiplied by a cutoff supported in \(D\)
and equal to one off the collar. Integration by parts gives
\[
 0\le \int_\Omega\chi_\varepsilon\kappa q(\beta)\,dS
 \le C\int_{D\cap\{\varepsilon<|T|<2\varepsilon\}}|\nabla T|\,dS
 \longrightarrow0 .
\]
Indeed, on the transition layer \(|V|\le 2\varepsilon\|b\|_\infty\),
and \(\nabla T\) is bounded on \(\overline D\). Since \(\kappa\ge c>0\)
and \(q(\beta)\) is continuous on \(\Omega\), it follows that
\(|\beta|\le B\) on every sheet. Every orbit that stays over
\(\Omega\) until time \(t>0\) therefore satisfies
\[
           ct\le \beta(\phi_t x)-\beta(x)\le 2B .
\]

The compact fibre \(K\) has a boundary point \(p\) in the open surface
graph \(L\). Nonzero points of \(T\) accumulate at \(p\), since a connected
zero neighbourhood of \(p\) would lie in its zero component \(K\).
Choose \(B_R(p)\Subset D\) so small that
\(|T(y)|\le L_0\,\operatorname{dist}(y,p)\) there. Fix \(t_0>2B/c\)
and start an orbit at a lift of a nonzero point \(x\) with
\(\operatorname{dist}(x,p)<Re^{-L_0t_0}\). Write \(x(t)\) for the
projected orbit. As long as it is defined in the ball, Gronwall gives
\[
 \operatorname{dist}(x(t),p)
       \le e^{L_0t}\operatorname{dist}(x,p)<R\qquad (0\le t\le t_0).
\]
The orbit exists through \(t_0\). Indeed, bounded speed gives an
interior limit at any finite maximal time at most \(t_0\). If this
limit were a zero \(z\), the local bound
\(|\dot x(t)|=|T(x(t))|\le C_z\operatorname{dist}(x(t),z)\)
would exclude finite-time arrival by Gronwall. At a nonzero limit
the orbit continues in a local sheet. The time bound at \(t_0\)
now gives \(ct_0\le2B\), a contradiction.
\end{proof}

For the rest of the proof let \(m\ge3\). Proposition~\ref{prop:rank-gap}
gives the decomposition
\begin{equation}\label{eq:gap}
 U=\{\rank\ang\ge m-1\},\qquad
 K_{\rm low}=S^m\setminus U=\{\rank\ang\le m-3\}.
\end{equation}
For the remainder of the higher-dimensional proof assume the hypotheses
of Theorem~\ref{thm:main} or Theorem~\ref{thm:thin}, and suppose for
contradiction that \(\ang\not\equiv0\). By homogeneity and the radial
identity in \eqref{eq:flat}, this is equivalent to \(A\not\equiv0\).

\section{Images of the low-rank set}\label{sec:images}

\begin{lemma}\label{lem:chord}
Let \(T:B^k\to\R^\ell\) and \(R:B^k\to\R^{k-2}\) be \(C^1\), with
\(|dR|\le c|T|\) locally. Put \(Z=T^{-1}(0)\). Then
\[
\begin{array}{c|l}
 k\ge4 & |R(Z)|=0,\\
 k=3 & |R(Z)|=0\quad\text{if }T\in W^{2,p}_{\loc},\ p>3/2,\\
 k=3 & |R(S)|=0\quad\text{if }S\subset Z\text{ is }\sigma\text{-finite for }\HH^2 .
\end{array}
\]
\end{lemma}
\begin{proof}
Let \(Q\Subset B\) be a cube of side \(\delta\). For every affine vector-valued function \(L\),
\begin{equation}\label{eq:chord}
 \diam R(Z\cap Q)\ \le\ 2c\sqrt{k}\,\delta\,\|T-L\|_{L^\infty(Q)} .
\end{equation}
Indeed, at both endpoints of a chord with endpoints in \(Z\cap Q\), \(|L|\le\|T-L\|_\infty\). The same bound holds on the chord by affine interpolation. Integrate \(|dR|\le c|T|\) along it.

On a compact subball choose a first Taylor polynomial for \(L\), and let \(\omega\) be a modulus of continuity of \(dT\). The right hand side of \eqref{eq:chord} is at most \(C\delta^2\omega(\sqrt{k}\delta)\). Covering with \(O(\delta^{-k})\) cubes gives an upper bound
\[
          C\,\delta^{\,2(k-2)-k}\omega(\sqrt{k}\delta)^{\,k-2}
\]
for the image volume. This tends to zero for \(k\ge4\), including \(k=4\). For \(k=3\), a cover of a set of finite \(\HH^2\) measure by cubes of diameters at most \(\delta\) gives an image length bounded by \(C\omega(C\delta)(1+\HH^2(S))\). Countable decomposition proves the last assertion.

For the Sobolev case take \(3/2<p<\infty\) and \(k=3\). Two Poincar\'e inequalities and the unit-cube embedding \(W^{2,p}\hookrightarrow C^0\) give
\[
 \inf_{L\ {\rm affine}}\|T-L\|_{L^\infty(Q)}
          \le C_p\,\delta^{\,2-3/p}\|D^2T\|_{L^p(Q)} .
\]
One can choose \(L\) so that \(T-L\) and its gradient have mean zero on \(Q\), and then rescale. For \(p=\infty\) choose any finite exponent \(>3/2\) locally.
For compact \(K\subset Z\) sum \eqref{eq:chord} over grid cubes meeting \(K\). With \(B_\delta\) their union, H\"older's inequality gives
\begin{equation}\label{eq:sum}
 |R(K)|\le C\sum_Q |Q|^{1-1/p}\|D^2T\|_{L^p(Q)}
       \le C |B_\delta|^{1-1/p}\|D^2T\|_{L^p(B_\delta)} .
\end{equation}
A Sobolev function has zero weak gradient almost everywhere on a level set. Apply this first to the components of \(T\), then to those of \(DT\). Thus \(D^2T=0\) almost everywhere on \(Z\). Since \(B_\delta\) lies within \(\sqrt3\delta\) of \(K\), the last factor tends to zero. Exhaust \(Z\) by compact sets.
\end{proof}

Taking \(k=3\) and \(T=\nabla R\) for \(R\in C^{2,1}_{\loc}\)
recovers the scalar critical-value estimate of \cite{Bates} in this dimension.

\begin{remark}
For \(0<\alpha<1\) the condition \(T\in C^{1,\alpha}\) alone permits
\(R(T^{-1}(0))\supset[0,1]\) when \(k=3\). In the unit cube retain the
eight corner cubes of side ratio \(a\) at each step, where
\[
      8^{-1/(2+\alpha)}<a<1/2.
\]
On the limit set \(K\), number the corners \(0,\ldots,7\) and put
\(h(x)=\sum_{\nu\ge1}j_\nu(x)8^{-\nu}\). Points whose first different
digits occur at position \(\ell\) satisfy
\[
 |x-y|\ge(1-2a)a^{\ell-1},\qquad
 |h(x)-h(y)|\le8^{1-\ell}\le C|x-y|^{\log8/\log(1/a)} .
\]
The exponent exceeds \(2+\alpha\). Thus \((h,0,0)\) are compatible
Whitney jets of order \(2+\alpha\) on \(K\). Extend them to
\(R\in C^{2,\alpha}\) on a ball containing \(K\)
\cite[Ch.~VI]{Stein}. Then \(T=\nabla R\) vanishes on \(K\), and
\(R(K)=[0,1]\). Whether an angular cubic can have a critical set
of this kind remains open in the unrestricted \(C^4\) case.
\end{remark}

Put \(d=m-2\) and \(D_*=\Psi(K_{\rm low})\). Regard complex matrices
as points of \(\R^N\) by taking real and imaginary parts. We claim
that every coordinate projection \(\pi:\R^N\to\R^d\) satisfies
\[
                            |\pi(D_*)|=0 .
\]
Write \(f=\pi\Psi\). At a point of \(K_{\rm low}\) put \(s=\rank df\).
Since \(s\le\rho\le m-3\), an invertible \(s\)-minor gives coordinates
\begin{equation}\label{eq:slicing}
 f(u,v)=(u,h(u,v)),\qquad k=\dim v=m-s,\qquad
 \rank df=s+\rank D_vh.
\end{equation}
If \(s=0\) omit \(u\). On each \(u\)-slice take \(R=h(u,\cdot)\)
and \(T=D_vh(u,\cdot)\) in Lemma~\ref{lem:chord}. At the points of
exact rank \(s\), \(T=0\). For \(k\ge4\) the \(C^2\) regularity of
\(f\) suffices.

If \(k=3\), then \(s=\rho=m-3\). Off \(\partial U\), a point of this
rank has a neighbourhood of constant angular rank \(m-3\), by lower
semicontinuity of rank and \eqref{eq:gap}. There \(\Psi\) has constant
rank, so its image is locally parametrized by \(m-3\) variables. Its
projection to \(\R^{m-2}\) has measure zero.

It remains to consider \(S_3\) of \eqref{eq:interface}. Where the
extra Sobolev hypothesis holds, \(f\in C^2\cap W^{3,p}_{\loc}\).
The coordinate change \eqref{eq:slicing} and its inverse have the same
regularity. Indeed \(D\Phi^{-1}=(D\Phi)^{-1}\circ\Phi^{-1}\). Two weak
derivatives of this identity involve bounded factors up to order two
of \(\Phi\) and terms linear in \(D^3\Phi\in L^p_{\loc}\).
Hence \(D_vh(u,\cdot)\in W^{2,p}_{\loc}\) for almost every \(u\).
Under the geometric hypothesis we use instead
\begin{equation}\label{eq:slice-measure}
   \int^{*}\HH^2(B\cap\{u=b\})\,db\le C\HH^{s+2}(B),
   \qquad s+2=m-1 .
\end{equation}
In a chart, a ball of radius \(r\) costs \(O(r^2)\) in each slice for
a set of parameters of measure \(O(r^s)\). Sum over a cover and let
the maximum radius tend to zero. The coordinate changes are locally
bi-Lipschitz. Thus almost every slice of \(S_3\) is \(\sigma\)-finite
for \(\HH^2\). For \(s=0\) this is the hypothesis itself.
Lemma~\ref{lem:chord} gives zero measure in either case. Fubini in the
output variables \(u\), followed by a countable cover of each rank
set, proves the claim. The sets being projected are Borel in the
charts, so their continuous images are Lebesgue measurable.

It follows that the covering dimension of \(D_*\) satisfies
\begin{equation}\label{eq:image-dimension}
                          \dim D_*\le m-3 .
\end{equation}

To see this, translate a cubical grid of mesh \(\delta\) in \(\R^N\).
For each choice of \(m-2\) coordinate directions, almost every translation
places all vertices of the projected grid outside \(\pi(D_*)\). Choose
one translation valid for every projection. Then at most \(m-3\) grid
hyperplanes meet at any point of \(D_*\). The set \(D_*\) is compact, so
in a bounded box containing it the hyperplanes can be thickened to narrow
bands with the same intersection bound. In each coordinate collapse the
interval between consecutive bands to the midpoint between their central
hyperplanes, and interpolate linearly across each band. At a point of
\(D_*\) at most \(m-3\) coordinates interpolate. The resulting map
sends \(D_*\) into a finite part of the \((m-3)\)-skeleton of the
midpoint grid and moves each point by at most \(\delta\) in the maximum
norm. Subdivide this polyhedron and take an open star cover of mesh
at most \(\delta\) and multiplicity at most \(m-2\). Its pullback covers
\(D_*\) with mesh at most \(3\delta\) and the same multiplicity bound.
Arbitrarily small \(\delta\) give \eqref{eq:image-dimension}.

\section{Neighbourhoods of the frame fibres}\label{sec:neighbourhoods}

An open subset of \(S^m\) is saturated if it contains the entire
\(\Psi\)-fibre through each of its points. To assign a label to an
eigenform at a low-rank fibre, we need to compare labels on the high-rank
part of a neighbourhood of that fibre.

\begin{lemma}\label{lem:local}
Suppose \(m\ge3\), \(\ang\not\equiv0\), and the low-rank image satisfies
\eqref{eq:image-dimension}. The open set \(U\) in \eqref{eq:gap} is nonempty and path connected, and
\(H_1(U;\mathbb Z)=0\). Each fibre has a neighbourhood basis of connected
saturated open sets. For every such neighbourhood \(N\), the set
\(N\cap U\) is nonempty and path connected.
\end{lemma}

\begin{proof}
We use integral coefficients. By Lemma~\ref{lem:fibre}, \(K_{\rm low}\)
is saturated and its map onto \(D_*\) is a proper surjection with
contractible fibres. The Vietoris--Begle theorem \cite{Begle} identifies
the \v Cech cohomology of these two compact spaces. By
\eqref{eq:image-dimension} it vanishes in degrees \(m-2,m-1,m\).
The vanishing in degree \(m\) gives \(K_{\rm low}\ne S^m\).
Alexander duality \cite[Ch.~6]{Spanier} in the other two degrees gives
\(\widetilde H_0(U)=H_1(U)=0\). These conclusions also hold if
\(K_{\rm low}=\varnothing\).

Let \(O\) be open and contain a fibre \(K\). Since \(\Psi\) is a closed
map on \(S^m\),
\[
 S^m\setminus\Psi^{-1}\!\left(\Psi(S^m\setminus O)\right)
\]
is a saturated open subset of \(O\) containing \(K\). Its component
containing \(K\) is open, and connectedness of the fibres makes it
saturated. This gives the required neighbourhood basis.

Fix a connected saturated open \(N\ne S^m\) and put
\(A_0=S^m\setminus N\) and \(B_0=A_0\cup K_{\rm low}\).
Both are compact and saturated. Relative Alexander duality and the
Vietoris--Begle isomorphisms for \(B_0\) and \(A_0\) give
\begin{align*}
 H_i(N,N\cap U)
 &\simeq \check H^{m-i}(B_0,A_0)\\
 &\simeq \check H^{m-i}\bigl(\Psi(B_0),\Psi(A_0)\bigr)\\
 &\simeq \check H^{m-i}\bigl(D_*,D_*\cap\Psi(A_0)\bigr).
\end{align*}
The last isomorphism is excision for the compact pair
\(\bigl(D_*\cup\Psi(A_0),\Psi(A_0)\bigr)\). For \(i=0,1\), its
cohomology vanishes by \eqref{eq:image-dimension}. The homology
sequence now gives \(H_0(N\cap U)\simeq H_0(N)=\mathbb Z\).
This proves the local assertion. The case \(N=S^m\) was proved in
the first paragraph.
\end{proof}

\section{Monodromy on the high-rank set}\label{sec:monodromy}
\begin{proposition}\label{prop:labels}
The signed eigenframes on \(U\) have trivial monodromy.
\end{proposition}
\begin{proof}
A generic insertion separates at least \(m-1\) nonzero axes at each
point of \(U\). Its remaining axis is their orthogonal complement.
The local ordered unit frames are \(C^1\). On overlaps they differ
by locally constant signed permutations. Their monodromy is a homomorphism
\[
       \pi_1(U)\longrightarrow B_m=(\mathbb Z/2)^m\rtimes S_m .
\]
Lemma~\ref{lem:local} gives \(\pi_1(U)_{\rm ab}=H_1(U;\mathbb Z)=0\).
The image is therefore perfect. For \(m=3,4\) the groups \(S_m\) and
\(B_m\) are solvable, so this image is trivial. For \(m\ge5\) the
transport computation in Proposition~\ref{prop:large-frame} gives
the assertion.
\end{proof}
In particular the eigenforms in \eqref{eq:angular-axes} admit a
global \(C^1\) ordering on \(U\).

\section{Global primitives and a compact level surface}\label{sec:level}

Keep \(m\ge3\) and the assumption \(A\not\equiv0\).
We first extend the ordered forms of Proposition~\ref{prop:labels}
from \(U\) to the sphere. Let \(K\) be a fibre of positive rank
\(r\le m-3\). By Lemma~\ref{lem:fibre} its \(r\) nonzero axes are
fixed along \(K\), and the absolute values of their coefficients are
bounded away from zero there. Choose one insertion separating the
\(r\) axes on \(K\), as in Section~\ref{sec:surface}. Spectral
projection continues their forms to a neighbourhood of \(K\).
Choose a connected saturated neighbourhood \(N\) of \(K\) inside it.
On \(N\cap U\) the global label of each continued form is locally
constant. Lemma~\ref{lem:local} makes this one label on all of
\(N\cap U\). Use these labels on \(K\) and set all other forms equal
to zero there. At rank zero set every form equal to zero.

Two such neighbourhoods of \(K\) contain a smaller saturated
neighbourhood whose intersection with \(U\) is nonempty. Thus both
assignments give the same labels. To see continuity at \(z\in K\),
retain the \(r\) separated forms on \(N\). Every fibre meeting \(N\)
lies in \(N\). Around any such fibre the same comparison identifies
these \(r\) labels with the continued forms, including at points of
low rank. The norm of any remaining form at \(w\in N\) is bounded
by the norm of the cubic obtained by subtracting the \(r\) separated
terms from \(\ang_w\). This bound tends to zero as \(w\to z\).
At a point of rank zero use \(|\alpha_i|\le|\ang|\).

The extensions are locally Lipschitz. Where \(\alpha_i=\lambda e^\flat\)
is nonzero, differentiating the eigenvector identities gives
\begin{equation}\label{eq:form-bound}
 X\lambda=(\nabla_X\ang)(e,e,e),\qquad
 \lambda\langle\nabla_X e,v\rangle=(\nabla_X\ang)(e,e,v)
 \quad(v\perp e).
\end{equation}
Thus \(\nabla\alpha_i\) is locally bounded up to the zero set. On a
coordinate segment integrate the bound on the open intervals where the
form is nonzero. By continuity its coefficients vanish at every interior
endpoint of those intervals, giving the same Lipschitz bound across the
zero set. The weak derivative of a Lipschitz coefficient vanishes almost
everywhere on its zero set. It follows that \(d\alpha_i=0\) in
distributions on \(S^m\). Mollification on coordinate balls gives local
primitives. Simple connectivity makes them global, so
\begin{equation}\label{eq:primitives}
         \alpha_i=d\phi_i,\qquad \phi_i\in C^{1,1}(S^m).
\end{equation}

Put \(d=m-2\). For distinct real numbers \(a_1,\ldots,a_m\) define
\(p_i=(1,a_i,\ldots,a_i^{d-1})^t\in\R^d\) and set
\[
 P_*=\sum_{i=1}^m p_i\phi_i,\qquad Q_*=\sum_{i=1}^m a_i^d\phi_i .
\]
At each point of \(U\) at least \(m-1=d+1\) of the forms in
\eqref{eq:primitives} are linearly independent. The corresponding
Vandermonde minors give
\begin{equation}\label{eq:vandermonde}
             \rank dP_*=d,\qquad \rank d(P_*,Q_*)=d+1
             \quad\text{on } U.
\end{equation}
To use these ranks on a compact level surface we must choose a value
of \(P_*\) outside \(P_*(K_{\rm low})\).

\begin{lemma}\label{lem:low-values}
The set \(P_*(K_{\rm low})\) has measure zero in \(\R^d\).
\end{lemma}
\begin{proof}
At a point of rank \(r\le m-3\), let \(I\) be the \(r\) indices with
nonzero coefficient. Their lines extend by separated spectral projections.
On a neighbourhood let
\[
 T=\ang-\sum_{i\in I}\lambda_i(e_i^\flat)^3,\qquad
 \pi_I:\R^d\longrightarrow\R^d/\Span\{p_i:i\in I\}.
\]
Fix smooth source coordinates \(x\) and a smooth local frame. The array
\(t=(T_{abc})\) of components in this frame is \(C^1\) and belongs to
\(W^{2,p}_{\loc}\) wherever \(\ang\) does. Indeed a separated spectral
projection is a smooth function of the matrix entries. At each point
of rank \(r\) in this neighbourhood \(T=0\).

The columns \(p_i\), \(i\in I\), are independent. Choose a linear map
\(L:\R^d\to\R^r\) sending them to the standard basis. At the centre
the rows of \(d(LP_*)\) are the \(r\) independent forms \(\alpha_i\),
\(i\in I\). Complete the actual outputs \(u=LP_*\) by source coordinates
\(v\) to obtain a \(C^{1,1}\) chart with inverse \(x=\psi(u,v)\).
Put \(\tilde t=t\circ\psi\). In the target coordinates \((L,\pi_I)\)
we have
\begin{equation}\label{eq:primitive-slices}
 (L,\pi_I)\circ P_*\circ\psi=(u,R(u,v)),\qquad
 |D_vR|\le C|\tilde t|,\qquad \dim v=m-r .
\end{equation}
Indeed \(d(\pi_I P_*)=\sum_{j\notin I}(\pi_Ip_j)\alpha_j\),
\(|\alpha_j|\le |T|\) for \(j\notin I\), and \(D\psi\) is locally
bounded. At \(r=0\) omit \(L\) and \(u\). We keep the components
in the fixed smooth frame. Where \(t\in W^{2,p}_{\loc}\), the weak
chain rule gives, componentwise,
\[
 D^2\tilde t=(D^2t\circ\psi)[D\psi,D\psi]+(Dt\circ\psi)D^2\psi
 \quad\text{almost everywhere}.
\]
The first term belongs locally to \(L^p\) by the bi-Lipschitz change
of variables. The second is locally bounded since \(t\in C^1\) and
\(\psi\in C^{1,1}\). Thus \(\tilde t\in W^{2,p}_{\loc}\) there.

If \(m-r\ge4\), apply Lemma~\ref{lem:chord} to each \(u\)-slice
of \eqref{eq:primitive-slices}. If \(m-r=3\), the points outside
\(\partial U\) have locally constant angular rank \(r\). There precisely
the \(r\) active forms remain and \(P_*\) has constant rank \(r<d\).
On \(S_3\), either \(\tilde t(u,\cdot)\in W^{2,p}_{\loc}\) on almost every
slice, or \eqref{eq:slice-measure} gives \(\sigma\)-finite \(\HH^2\)
there. Lemma~\ref{lem:chord} applies again. Fubini in \(u\) gives the
claim on each chart. Countably many charts suffice.
\end{proof}

\begin{proof}[Proof of Theorems \ref{thm:main} and \ref{thm:thin}]
Dimension three was settled in Section~\ref{sec:surface}. Let \(m\ge3\)
and suppose \(A\not\equiv0\). Lemma~\ref{lem:local} gives \(U\ne\varnothing\).
By \eqref{eq:vandermonde}, \(P_*(U)\) is open. Lemma~\ref{lem:low-values}
gives \(b\in P_*(U)\setminus P_*(K_{\rm low})\). Thus
\[
       L_b=P_*^{-1}(b)\subset U,\qquad T_zL_b=\ker dP_*(z).
\]
This is a nonempty compact \(C^1\) surface without boundary.
At a maximum \(z\) of \(Q_*|_{L_b}\) we have
\[
 dQ_*(z)|_{\ker dP_*(z)}=0,\qquad
 \rank d(P_*,Q_*)(z)=\rank dP_*(z)=d ,
\]
contrary to \eqref{eq:vandermonde}. Hence \(\ang=0\).
Radial vanishing and homogeneity give \(D^3E=0\) on \(V^\circ\).
The single positive definite form \(q=D^2E\) satisfies
\(2E(y)=q(y,y)\) by \eqref{eq:euler}.
\end{proof}
\begin{remark}
The two hypotheses on \(S_3\) may also be used on different parts of
the interface. Let \(n\ge4\), and let \(E\in C^4(V^\circ)\) be a
positive two-homogeneous energy with \(D^2E\) positive definite and
flat. For an open set \(O\subset\Sigma\) write
\(\mathcal C(O)=\{ty:y\in O,\ t>0\}\). Then \(E\) is quadratic if,
for some \(p>3/2\),
\[
 E\in W^{5,p}_{\loc}(\mathcal C(O)),\qquad
 S_3\setminus O\ \text{has \(\sigma\)-finite \(\HH^{m-1}\) measure}.
\]
Indeed, in each of \eqref{eq:slicing} and \eqref{eq:primitive-slices},
apply the Sobolev case of Lemma~\ref{lem:chord} in charts over
\(S_3\cap O\). On \(S_3\setminus O\), \eqref{eq:slice-measure}
gives \(\sigma\)-finite \(\HH^2\) measure on almost every
three-dimensional slice, so the geometric case of the same lemma
applies. Fubini gives the two null images as before. Taking
\(S_3\subset O\) recovers the local hypothesis stated after
Theorem~\ref{thm:thin}. The argument leaves the unrestricted
\(C^4\) case open in higher dimensions.
\end{remark}

\begin{corollary}\label{cor:spherical}
Let \(M^m\) be a complete Riemannian manifold of constant sectional
curvature \(1\). A commuting Codazzi cubic \(C\) on \(M\) vanishes if
\[
 \begin{array}{ll}
 m=2:   & C\in C^0\cap W^{1,2}_{\loc},\\
 m\ge3: & C\in C^1\cap W^{2,p}_{\loc}\quad\text{for some }p>3/2 .
 \end{array}
\]
\end{corollary}
\begin{proof}
Lift \(C\) to the round sphere. For \(m=2\), use Lemma~\ref{lem:surface}.
For \(m\ge3\), set \(\pi_uX=X-\langle X,u\rangle u\) and define
on \(\R^{m+1}\setminus\{0\}\)
\[
 B_{ru}(X,Y,Z)=r^{-1}C_u(\pi_uX,\pi_uY,\pi_uZ),\qquad
 \langle A_XY,Z\rangle=B_{ru}(X,Y,Z).
\]
The insertions commute and \(A_X(ru)=0\). At \(r=1\) the purely
tangential part of \(\nabla^0B\) is \(\nabla^{S^m}C\).
For \(X,Y,Z\perp u\), differentiation in the radial slot gives
\[
  (\nabla^0_u B)(X,Y,Z)=-C(X,Y,Z)
     =(\nabla^0_X B)(u,Y,Z).
\]
Components with two radial entries vanish. Codazzi and homogeneity now
give \(dA=0\) everywhere. The cone satisfies precisely \eqref{eq:flat},
with angular cubic \(C\). If \(C\not\equiv0\), its \(W^{2,p}_{\loc}\)
regularity gives \eqref{eq:image-dimension} by Section~\ref{sec:images}.
The argument from Section~\ref{sec:fibres}
through \eqref{eq:vandermonde} and the maximum on \(L_b\) therefore
gives \(C=0\) on the sphere. It vanishes on \(M\) as well.
\end{proof}

\appendix
\section{Transport of the signed frame in dimensions at least six}
\label{sec:transport-app}
We give the transport argument for \(m\ge5\). On a small box in \(U\) choose an
index \(i\) so that \(\lambda_j\ne0\) for \(j\ne i\). Put
\(\theta_i=e_i^\flat\). For distinct \(i,j,k\), Codazzi gives
\[
        \lambda_k\langle\nabla_{e_j}e_k,e_i\rangle=0.
\]
Hence \(\ker\theta_i\) is integrable. Choose a \(C^1\) Frobenius chart
\(\Phi(x,t)\) with connected plaques, orienting \(t\) so that
\[
   \Phi^*\theta_i=h(x,t)\,dt,\quad h>0,\qquad
   \Phi^*\alpha_i=df(t),\quad f'(t)=(\lambda_i\circ\Phi)h .
\]
Here \(h\) is continuous. A primitive of the closed form \(\alpha_i\)
is constant along each plaque, which gives \(f\). On \(Z_i=\{f'=0\}\),
the two-axis Codazzi identity gives
\[
 \lambda_j\langle\nabla_{e_i}e_i,e_j\rangle
   =\lambda_i\langle\nabla_{e_j}e_j,e_i\rangle=0\qquad(j\ne i).
\]
Together with integrability this yields \(d\theta_i=0\) on each such
plaque. Stokes' formula for \(C^1\) rectangles gives in distributions
\[
    \partial_{x_j}h=(\Phi^*d\theta_i)(\partial_{x_j},\partial_t).
\]
Integrating the continuous right side in \(x_j\) and using continuity of
\(h\) gives the classical derivative along each plaque.
Thus the identity holds along every plaque, and
\[
                    h(x,t)=h_0(t)\qquad(t\in Z_i).
\]
We may take \(h_0(t)=h(0,t)\) on the transverse interval.

On a relatively compact box let \(S_f\) be the set of atoms of the
measure \(f_*(\mathbf1_{Z_i}h_0\,dt)\). Choose a Lipschitz function \(b\)
on the transverse interval with
\begin{equation}\label{eq:transverse-atoms}
   b'(t)=\mathbf1_{Z_i\cap f^{-1}(S_f)}(t)\,h_0(t)
   \quad\text{almost everywhere}.
\end{equation}
In frame coordinates write \(\varepsilon_0,\ldots,\varepsilon_m\)
for the standard basis, with \(\varepsilon_0\) radial. Let \(J_i\)
send \(\varepsilon_0\) to \(\varepsilon_i\), \(\varepsilon_i\) to
\(-\varepsilon_0\), and the other basis vectors to zero. Prescribe
transport between two points of the box by
\[
                 \exp\bigl(-J_i[b(t_1)-b(t_0)]\bigr).
\]
These prescriptions agree in the frame bundle. Indeed, if the same axis
can vanish in both boxes, the transverse parameters differ locally by
reparametrization, and the primitives \(f\) differ by a constant.
On a smaller interval every atom of the restricted measure was an
atom before restriction. An old atom lost under restriction contributes
zero mass on the smaller interval. Thus \eqref{eq:transverse-atoms}
gives the same differential there. A sign change of the axis
changes the signs of both its dual form and the corresponding rotation
generator. If different axes are designated, all coefficients are
nonzero on the overlap, so both transports are the identity in frame
coordinates. The local endpoint formulas thus define a flat transport
on \(U\times\R^{m+1}\).

\begin{lemma}\label{lem:atomic-transport}
The transport defined by \eqref{eq:transverse-atoms} has trivial holonomy.
\end{lemma}

\begin{proof}
Choose a representative \(\gamma:[0,L]\to U\) of a based loop class
such that, almost everywhere,
\[
  (\alpha_j-\alpha_k)(\dot\gamma)\ne0 \quad(j\ne k),\qquad
  \alpha_j(\dot\gamma)\ne0 \quad\text{where }\lambda_j\ne0 .
\]
The first condition concerns angular indices. The covectors in these
conditions are nonzero at the indicated points. To choose the loop,
vary a smooth representative by the exponential map in a frame along
the parameter interval. Multiply two independent vector parameters
by \(s(L-s)\) and \(s^2(L-s)\). Their Wronskian is
\(s^2(L-s)^2>0\) for \(0<s<L\), so the position and velocity vary
independently there. At each position the excluded velocities lie in a
finite union of hyperplanes. Fubini on compact subintervals and a
countable exhaustion give the two conditions for almost every small
perturbation, with endpoints fixed.

Continue the frame \(O=(\gamma,e_1,\ldots,e_m)\) along the loop, and set
\[
  M=O^tO',\qquad \Phi_0=0,\qquad
  \Phi_j(s)=\int_0^s\alpha_j(\dot\gamma(u))\,du .
\]
Let \(H_\sigma(s)\) denote transport for \eqref{eq:unitary} from
\(\gamma(0)\) to \(\gamma(s)\), in the fixed ambient coordinates. Put
\(D_\sigma=\operatorname{diag}(e^{i\sigma\Phi_j})\) and
\(V_\sigma=D_\sigma O^tH_\sigma O(0)\). Differentiation cancels the
diagonal part coming from \(A_{\dot\gamma}\). Since \(H_\sigma(L)=I\),
\begin{equation}\label{eq:moving-transport}
 \begin{split}
   (V_\sigma'V_\sigma^{-1})_{jk}
       &=-M_{jk}e^{i\sigma(\Phi_j-\Phi_k)},\\
   V_\sigma(0)&=I,\qquad
   V_\sigma(L)=D_\sigma(L)O(L)^tO(0).
 \end{split}
\end{equation}
Each entry of the endpoint is the Fourier transform of a pure point
measure.

To compute the atomic part from the differential equation, put
\(\psi_{jk}=\Phi_j-\Phi_k\), and retain for the pair \(j,k\) the times at
which \(\psi_{jk}\) takes an atom of \((\psi_{jk})_*(|M_{jk}|\,ds)\).
Expand the solution in ordered iterated integrals. Each term is the
Fourier transform of the pushforward of a product of amplitudes on an
ordered simplex by the sum of its phases. The sum of total variations
is bounded by the exponential series in
\(\int_0^L\sum_{j,k}|M_{jk}|\,ds\). Terms with every time retained give
pure point measures, since their frequencies form a countable set. In
any term with a discarded time, fix the other time variables and a
frequency. The discarded variable is restricted to a level of zero
coupling measure. Fubini on the simplex makes this term nonatomic.
Uniqueness of the Fourier transform of finite measures and
\eqref{eq:moving-transport} therefore identify the endpoint, for every
\(\sigma\), with the endpoint obtained by retaining these times alone.

An absolutely continuous phase has derivative zero almost everywhere
on each of its levels. The choice of \(\gamma\) therefore excludes
atoms for distinct angular indices. For a radial--angular pair
\((i,0)\), its atomic mass in a box can occur only where
\(\lambda_i=0\). Subdivide the loop into finitely many intervals
lying in local boxes. On one such interval \(I\), use the local frame
continued along the path and let \(i\) denote the possible zero slot.
Write \(t(s)\) for the transverse coordinate. Then
\[
 \Phi_i(s)=f(t(s))+c,\qquad
 M_{i0}(s)=\theta_i(\dot\gamma(s))=h(x(s),t(s))t'(s).
\]
Let \(\nu_\gamma=(\Phi_i)_*(|M_{i0}|\,ds)\) for this pair along the
whole loop. Denote by \(\nu_I\) the pushforward of the same positive
measure restricted to \(s\in I\) with \(t(s)\in Z_i\). If \(N_I(t)\)
counts the preimages of \(t\) on \(I\), the one-dimensional area
formula gives
\begin{equation}\label{eq:passage-measure}
 \nu_I=(f+c)_*(\mathbf1_{Z_i} h_0 N_I\,dt)
       \ll (f+c)_*(\mathbf1_{Z_i} h_0\,dt)=:\nu_{\mathrm{box}} .
\end{equation}
Here \(h=h_0\) on every plaque over \(Z_i\). Also
\(\nu_I\le\nu_\gamma\). Every atom of \(\nu_I\) is therefore an atom
of both \(\nu_\gamma\) and \(\nu_{\mathrm{box}}\). The two latter
atom sets differ by at most countably many frequencies, each of
zero \(\nu_I\)-mass. They select the same times on
\(I\cap t^{-1}(Z_i)\) up to \(|M_{i0}|\,ds\)-measure zero.

The atoms of \(\nu_{\mathrm{box}}\) are \(c+S_f\). Returning to the
signed coefficient, \eqref{eq:transverse-atoms} gives, almost everywhere
on \(I\),
\[
 \mathbf1_{Z_i\cap f^{-1}(S_f)}(t(s))\,M_{i0}(s)
       = b'(t(s))\,t'(s)=(b\circ t)'(s).
\]
For the pair \((0,i)\) the phase is \(-\Phi_i\), so reflection of the
frequencies selects the same times. Since \(M_{0i}=-M_{i0}\), at
\(\sigma=0\) the retained coefficient is \(-J_i(b\circ t)'\) on each interval.
Its endpoint in the moving frame is \(O(L)^tO(0)\) by \eqref{eq:moving-transport}.
Changing back to ambient coordinates gives the identity. Flatness
extends this conclusion to every representative of the loop class.
\end{proof}

\begin{proposition}\label{prop:large-frame}
For \(m\ge5\) the signed eigenframe on \(U\) has trivial monodromy.
\end{proposition}

\begin{proof}

Use Lemma~\ref{lem:atomic-transport} to
identify all fibres by parallel transport, and let \(F_0:U\to S^m\)
be the image of the radial unit section in this identification. In
each box \(F_0\) moves in one radial--angular plane by the angle
\(b(t)-b(t_0)\). The box maps into a great circle, and the
images of the angular frame vectors are round-parallel along it.
In fact only the \(i\)-th angular vector varies, and its derivative
is radial almost everywhere.

Cover a loop \(\gamma\) by finitely many boxes. The component of the
union of their great circles and points containing \(F_0\circ\gamma\)
is a finite graph \(\Gamma\), after coincident circles are identified
and intersections made vertices. Since \(\pi_1(U)\) is perfect,
\([\gamma]\) belongs to each of its derived subgroups. For a fixed
depth \(d\), finitely many loops and homotopies express this membership
by iterated commutators. Their compact images have a finite box cover.
The corresponding graph \(\Gamma_d\) contains \(\Gamma\), after
subdivision, and
\[
        [F_0\circ\gamma]\in\pi_1(\Gamma_d)^{(d)} .
\]
The inclusion of a connected subgraph splits on fundamental groups,
as one sees by extending a spanning tree. The loop class thus belongs
to \(\pi_1(\Gamma)^{(d)}\) for every \(d\). A free group is residually
nilpotent \cite{Magnus}, so the intersection of these derived subgroups
is trivial. Parallel frames on edge stars have locally constant
transitions, so round parallel transport on this graph of geodesic
arcs is homotopy invariant. Hence the angular frame returns to its initial
value on \(\gamma\). Its signed monodromy is trivial, as asserted.
\end{proof}
\par\medskip
\begin{samepage}
	\noindent\textbf{Acknowledgments:} This study was funded by the National Key R \& D Program of China (Grant No. 2024YFA1013203) and the Special Project of Chongqing Municipal Science and Technology Bureau (Grant No. 2025CCZ015). The authors used ChatGPT 6 Astra to draft and revise text, and to develop and check proofs. The authors reviewed and verified all such output and take full responsibility for the content of this paper.
	\par\end{samepage}

\end{document}